\documentclass{article}

\usepackage{amssymb}
\usepackage{amsmath}
\usepackage{amsthm, amsfonts, mathrsfs}

\newtheorem{thm}{Theorem}[section]
\newtheorem{cor}[thm]{Corollary}
\newtheorem{prop}[thm]{Proposition}

\newtheorem{lem}[thm]{Lemma}

\newtheorem{qu}[thm]{Question}

\newcommand{\rel}[1]{\ensuremath{\mathbf{#1}}}

\newcommand{\Brel}[1]{\rel{B}(#1)}        % base structure
\newcommand{\Nrel}[1]{\rel{N}(#1)}        % network structure

\newcommand{\leT}{\ensuremath{\leq_T}}
\newcommand{\geT}{\ensuremath{\geq_T}}
\newcommand{\eqT}{\ensuremath{=_T}}

\newcommand{\gtq}{\ge_{T}}

\newcommand{\te}{=_{T}}

\DeclareMathOperator{\cof}{cof}  
 
\DeclareMathOperator{\cel}{cel}

\newcommand{\nw}[1]{\ensuremath{nw(#1)}}      
\newcommand{\hg}[1]{\ensuremath{hg(#1)}}     
\newcommand{\hd}[1]{\ensuremath{hd(#1)}}      
\newcommand{\hL}[1]{\ensuremath{hL(#1)}}

\newcommand{\Przero}{\mathrm{Pr}_0}

\newcommand{\cl}[1]{\overline{#1}}

\title{The Base and Network Structures II: \\ Between Hereditarily Good and Cosmic}
\author{Ziqin Feng and Paul Gartside}
\date{December 7, 2026}

\begin{document}

\maketitle

\begin{abstract}
The network structure of a space $X$ is the relation $\Nrel{X}$ under which a point–neighborhood pair $(x,U)$ is related to a set $N$ when $x\in N\subseteq U$. Its cofinal sets are the networks of $X$ and its antichains are the weakly separated families. 
So $X$ is cosmic exactly when $\Nrel{X}$ has countable cofinality, and hereditarily good exactly when $\Nrel{X}$ is ccc. Tkachenko asked whether, for regular spaces, these two conditions coincide. That gap is probed.

From Shelah's coloring $\mathrm{Pr}_0(\aleph_2,\aleph_2,2,\aleph_0)$ are constructed $2^{\aleph_2}$ Tychonoff spaces with 
$\hg{X^{\omega_1}}=\omega_1<\omega_2=\nw{X}$, whose network structures form an antichain in the Tukey order. For compact monotonically normal spaces,  hereditarily good implies metrizable. However a Luzin set gives a monotonically normal example, and a super Luzin set a compact one. For function spaces, Tukey order restrictions on appropriate network structures imply  $C_p(X)$ is hereditarily good exactly when every finite power of $X$ is.  Finally,  questions of R\'{i}os-Herrej\'{o}n on Pixley-Roy/O\v{c}an hyperspaces are answered. In \textsc{ZFC}  the cellularity of $\mathcal{F}[X]$ can lie strictly above $\hg{X}$ and strictly below $\hg{X^\omega}$. Consistently, $X$ can be hereditarily good with $\mathcal{F}[X]$ not ccc, or $\mathcal{F}[X]$ can be ccc with $X^2$ not hereditarily good.

\smallskip
Keywords: Chain conditions, Tukey order, network structure, base structure, cardinal invariants, cosmic, second countable, hereditarily good, compact, LOTS, monotone normality, function spaces, hyperspaces, Luzin sets, strong colorings.

MSC Classification: 03E04, %(Ordered sets and their cofinalities; pcf theory) %03E17 (Cardinal characteristics of the continuum),
%06A07 (Combinatorics of partially ordered sets), 
54A25, %(Cardinality properties (cardinal functions and inequalities, discrete subsets)), 
54A35; %(Consistency and independence results in general topology)
%54D45, (Local compactness, $\sigma$-compactness)
%54D50 ($k$-spaces),
%54D55 (Sequential spaces), 
03E02, %(partition relations), 
03E50, %(CH and MA), 
54B20, %(Hyperspaces), 
54C35, %(Function spaces),
54D30, %(compactness)
54F05. %(Linearly ordered topological spaces, generalized ordered spaces, and partially ordered spaces)
\end{abstract}

\section{Introduction}
A family of points and open neighborhoods, $\{(x_\alpha,U_\alpha) : \alpha \in \kappa\}$, in a topological space  is \emph{weakly separated} if for all $\alpha \ne \beta$ we have $x_\alpha \notin U_\beta$ or $x_\beta \notin U_\alpha$, and a space is \emph{hereditarily good} if all of its weakly separated families are countable. Hereditarily good spaces are hereditarily separable and hereditarily Lindel\"{o}f, since left and right separated families are weakly separated. Further, cosmic spaces (those with a countable network) are easily seen to be hereditarily good. 
Tkachenko, when he introduced hereditarily good spaces, \cite{Tka}, asked whether the converse is true for regular spaces (see \cite[Question~16]{GrM}). This long standing question remains open. 
There are many consistent examples of regular, hereditarily good spaces that are not cosmic (\cite{JSS2}, and see \cite{JSS3}); for Hausdorff spaces there are \textsc{ZFC} examples, \cite{DJ, FG_BN1}; and under \text{OCA} cometrizable, hereditarily good spaces are cosmic, \cite{Gr,Tod}.

The relational approach introduced in \cite{FG_BN1} gives a new perspective on the problem. 
The \emph{base structure} and \emph{network structure}  of a space $X=(X,\mathcal{T}_X)$ are, respectively, $\mathbf{B}(X)=(\mathop{Nbds}(X),\mathcal{T}_X',b)$ and $\mathbf{N}(X)=(\mathop{Nbds}(X),\mathbb{P}'(X),b)$, 
where $\mathcal{T}_X'=\mathcal{T}_X \setminus \{\emptyset\}$ and $\mathbb{P}'(X)=\mathbb{P}(X)\setminus \{\emptyset\}$, 
$b$ is the general relation defined  by $(x,S)bT$ if and only if $x \in T \subseteq S$ (`$b$'  for  `between'), and 
$\mathop{Nbds}(X)=\bigcup_{x \in X} \mathop{Nbds}(x,X)$ where 
$\mathop{Nbds}(x,X)$ is all neighborhood pairs  $(x,U)$. 
The cofinal sets of $\Brel{X}$ are the bases of $X$; the cofinal sets of $\Nrel{X}$ are the networks of $X$; and antichains of both $\Brel{X}$ and $\Nrel{X}$ are precisely the weakly separated families. 
Thus $X$ is cosmic if and only if $\Nrel{X}$ has countable cofinality, and is hereditarily good if and only if $\Nrel{X}$ is ccc. Tkachenko's question is whether, for network structures of regular spaces, the countable chain condition and countable cofinality can coincide. 
For general relations these are widely different. 
Between them is a hierarchy of chain conditions, including calibres and $\sigma$-boundedness properties, each of which yields a strengthening of hereditary goodness. Some of these have been independently introduced and studied, see \cite{JSS2}, including in connection with chain conditions of Pixley-Roy/O\v{c}an hyperspaces. 
The finest relevant invariant of $\Nrel{X}$ is its Tukey type, which determines its cofinality, cellularity and all calibres and $\sigma$-boundedness properties. In this paper we explore the gap between `hereditarily good' ($\Nrel{X}$ ccc) and `cosmic' ($\Nrel{X}$ has countable cofinality) from five directions.

\paragraph{Moving One Cardinal Up} A negative answer to Tkachenko's question is a regular space, $X$, with $\hg{X}=\omega <\nw{X}$, where $\hg{X}$ is the cellularity of $\Nrel{X}$ (hereditary goodness degree, the supremum of sizes of weakly separated families) and $\nw{X}$ is the cofinality of $\Nrel{X}$ (network weight, the minimum size of a network for $X$). 
From Shelah's coloring principle, $\Przero(\aleph_2,\aleph_2,2,\omega)$, which holds in \textsc{ZFC}, \cite{Sh572,Shg}, we construct $2^{\omega_2}$-many examples of regular spaces, $X$, with $\hg{X^{\omega_1}}=\omega_1 < \omega_2=\nw{X}$ (Theorem~\ref{th:zfc_hg_gap}).

\paragraph{Many Tukey Types} If, consistently, every regular hereditarily good space is cosmic, then there would be just two Tukey types of $\mathbf{N}(X)$ when $nw(X)\le \omega_1$, namely, $(\omega,=)$ and $(\omega_1,=)$, \cite{FG_BN1}. One cardinal up we have the opposite extreme. The spaces in the family above all have network weight equal to $\omega_2$, and their network structures are pairwise Tukey-incomparable. Moreover, the same is true of their base structures, and the base and network structures of their function spaces. These Tukey antichains have maximal size among spaces of size and weight $\omega_2$. 
Assuming $\Przero(\aleph_1,\aleph_1,2,\omega)$, which holds if $\mathfrak{b}=\omega_1$, for example, the same coloring construction gives analogous  $2^{\omega_1}$-sized Tukey antichains - again of maximal size among spaces of size and weight $\omega_1$. See Theorem~\ref{th:hg_anti}. 

\paragraph{Special Classes} For linearly ordered topological spaces (\textsc{LOTS}), and their subspaces, hereditarily good implies cosmic, \cite{FG_BN1}. Monotonically normal spaces share much in common with \textsc{LOTS}, particularly their cardinal invariants, see \cite{Ga}. Indeed M.E~Rudin, \cite{MER}, showed that every compact monotonically normal space is the continuous image of a compact \textsc{LOTS}. Using this we show, see  Theorem~\ref{th:cptmn}, in \textsc{ZFC}, that every compact, monotonically normal, hereditarily good space is metrizable (hence cosmic). 
However, compactness can not be dropped here. If there is a Luzin set then a subspace of one of Kato's cyclic monotonically normal topologies on the Cantor set (\cite{Kato}) is hereditarily good but not cosmic, see Theorem~\ref{th:mn_not_hg}.

It turns out that monotone normality also can not be omitted. If there is a super Luzin set then there is a compact, hereditarily good space that is not cosmic (Theorem~\ref{th:cpt_hg_not_c}). 

\paragraph{Operations and Function Spaces} Cosmic spaces are closed under finite (indeed, countable) products, and, in general, $\nw{X \times Y}=\nw{X}.\nw{Y}$ for all spaces $X,Y$. 
In contrast, there are consistent examples -- such as the `compact, hereditarily good not cosmic' space above -- of hereditarily good spaces whose square is not hereditarily good, and, in \textsc{ZFC}, regular spaces $X$ with $\hg{X} < \hg{X^2}$ (Theorem~\ref{th:zfc_hg_gap}). 

Spaces all of whose finite powers are hereditarily good are called \emph{strongly hereditarily good}. 
Since `calibre~$\omega_1$' is productive (for general relations), if $\Nrel{X}$ is calibre~$\omega_1$ then $X$ is strongly hereditarily good.
Hart \& Kunen, \cite{HK},  showed that under $\mathrm{MA}_{\omega_1}$ every regular strongly hereditarily good space, $X$, has $\Nrel{X}$ calibre~$\omega_1$. 
While Juh\'{a}sz et al, \cite{JSS2}, showed that under $\mathrm{MA}_{\omega_1}$ every regular strongly hereditarily good space of size and weight no more than $\omega_1$  is cosmic. 
Again Theorem~\ref{th:zfc_hg_gap} shows these both fail in \textsc{ZFC}, one cardinal up.

Now we turn to function spaces. 
Recall  $C_p(X)$ is all continuous real valued functions on $X$ with the pointwise topology,
A space $X$ is cosmic if and only if $C_p(X)$ is cosmic, and in fact it is a theorem of  Arhangel'ski\u{\i}, \cite{Arh}, that $\nw{X}=\nw{C_p(X)}$. 
For a Tychonoff space $X$, we have that 
$\Nrel{X^\omega}$ has the same Tukey type as 
$\Nrel{C_p(X)^\omega}$ 
(Proposition~\ref{pr:XomCpom}), a Tukey form of Arhangel'skii's theorem; and crucially $\Nrel{C_p(X)}\times(\kappa,=)\geT\Nrel{X^\omega}$, where $\kappa=hg(C_p(X))$ (Theorem~\ref{th:XomCp}).
The latter result allows us to transfer calibres from $C_p(X)$ to $X^{\omega}$. 
In particular, $C_p(X)$ is hereditarily good if and only if $X$ is strongly hereditarily good -- 
a Tukey version of Velichko's theorem, \cite{Vel},  that $C_p(X)$ is hereditarily separable if and only if all finite powers of $X$ are hereditarily Lindel\"{o}f -- and more generally, $hg(C_p(X))= hg(X^{\omega})$, and $\Nrel{X}$ has calibre~$\omega_1$ if and only if $\Nrel{C_p(X)}$ has calibre~$\omega_1$.  
Tkachenko's question for the function spaces, $C_p(X)$, is therefore equivalent to the question restricted to strongly hereditarily good spaces. 
It has a negative answer if $\mathfrak{b}=\omega_1$, 
via any (Tychonoff) strongly hereditarily good space which is not cosmic.  
It has a positive answer  under $\mathrm{MA}_{\omega_1}$, when restricted to spaces of size and weight no more than $\omega_1$, via `$C_p(X)$ hereditarily good implies $X$ strongly hereditarily good' plus the Juh\'{a}sz et al result cited above, and Arhangel'ski\u{\i}'s theorem).
In this context let us also note that in  \textsc{ZFC} there is a space $X$ with $hg(C_p(X))\le\omega_1<\omega_2=nw(C_p(X))$, via Shelah's coloring principle.

\paragraph{Hyperspaces} Let $X$ be a $T_1$ space, and define $\mathcal{F}[X]$ to be the space with underlying set all non-empty finite subsets of $X$, and basic open sets  $[F,U]=\{ G \in \mathcal{F}[X] : F \subseteq G \subseteq U\}$, where open $U$ contains finite $F$. This space is variously called the \emph{Pixley-Roy} or \emph{O\v{c}an} space.  It turns out that chain conditions of the space $\mathcal{F}[X]$ are closely related to those of the network relation, $\Nrel{X}$. 

Sakai showed \cite{Sakai} that $\mathcal{F}[X]$ is precalibre $\omega_1$  if and only if $\mathbf{N}(X)$ has calibre $\omega_1$. 
McIntyre \cite{McIntyre} showed that if $X$ is strongly hereditarily good  then $\mathcal{F}[X]$ is ccc, while if $\mathcal{F}[X]$ is ccc then $X$ is hereditarily good. 
Under $\mathrm{MA}_{\omega_1}$, of course, ccc spaces are precalibre $\omega_1$, and hence if $\mathcal{F}[X]$ is ccc it is precalibre $\omega_1$, and $X$ is strongly hereditarily good.
The natural questions then, raised  in \cite{R-H} are: (1) (i) if $X$ is hereditarily good then is $\mathcal{F}[X]$ necessarily ccc? (ii) is $c(\mathcal{F}[X]) \le \hg{X}$? and (2) (i) if $\mathcal{F}[Y]$ is ccc then is $Y$ strongly hereditarily good? (ii) $\hg{Y^{\omega}} \le c(\mathcal{F}[Y])$? 
(Question~4.16 of \cite{R-H} asks if the negations of (1) and (2) hold.) 
Theorem~\ref{th:PR1} shows (1)(i) and (2)(i) are both consistently false. Theorem~\ref{th:PR2} shows that (1)(ii) and (2)(ii) are both  false in \textsc{ZFC}.

The paper is organized as follows. First some preliminaries are established in Section~\ref{sec:prelim}. Powers and function spaces are treated in Section~\ref{sec:powers}, the coloring examples and the antichains in Section~\ref{sec:zfc_exs}, compact and monotonically normal spaces in Section~\ref{sec:cpt_MN}, and hyperspaces in Section~\ref{sec:hyper}.

\section{Preliminaries}\label{sec:prelim}

\subsection{Relations} The base and network structures are binary, heterogeneous relations. Such a relation has three components, $\mathbf{A}=(A_-,A_+,A)$, where $A_-$ is the domain, $A_+$ the co-domain and $A$ is a general relation (a class of pairs, we write $xAy$ when  $(x,y) \in A$). 
We abbreviate, for $\kappa$ any cardinal, $(\kappa,\kappa,=)$ to $(\kappa,=)$.

\subsubsection{Operations on Relations}
Suppose we have relations $\mathbf{A}=(A_-,A_+,A)$ and  $\mathbf{B}=(B_-,B_+,B)$. Then $\mathbf{A} \times \mathbf{B}$ is the standard product, $(A_-\times B_-,A_+\times B_+,A\times B)$, where $(x,x') (A \times B) (y,y')$ if $xAy$ and $x'By'$. 
Define the sum relation, $\mathbf{A} + \mathbf{B}$,  to be $(A_- \oplus B_-,A_+ \oplus B_+,S)$ where $x S y$ if and only if either $x \in A_-$, $y \in A_+$ and $xAy$ or $x\in B_-$, $y\in B_+$ and $xBy$. 

More generally, suppose $\{\mathbf{A}_\lambda=((A_\lambda)_-,(A_\lambda)_+,A_\lambda) : \lambda \in \Lambda\}$ is a family of relations, then its sum is, $\sum_{\lambda \in \Lambda} \mathbf{A}_\lambda = (\bigoplus_{\lambda \in \Lambda} (A_\lambda)_-,\bigoplus_{\lambda \in \Lambda} (A_\lambda)_+, S)$ where $x S y$ if and only if for some $\lambda$, $x\in (A_\lambda)_-, y \in (A_\lambda)_+$ and $xA_\lambda y$.

\subsubsection{Cofinality and Chain Conditions}
Given a relation $\mathbf{A}=(A_-,A_+,A)$, a  subset $C$ of $A_+$ is \emph{cofinal} if for every $x$ in $A_-$ there is a $y$ in $C$ such that $xAy$, while a subset $S$ of $A_-$ is  \emph{bounded} (by some $y$ in $A_+$) if $xAy$ for all $x$ in $S$, and $S$ is an \emph{antichain} if every pair of distinct elements of $S$ is unbounded. 
The \emph{cofinality} of relation, $\cof \mathbf{A}$, is the minimum size of a cofinal set, and the \emph{cellularity}, $\cel \mathbf{A}$, is the supremum of sizes of antichains. Always $\cel \mathbf{A} \le \cof \mathbf{A}$. 

The relation $\mathbf{A}$ has the \emph{countable chain condition}, abbreviated \emph{ccc}, if all antichains are countable, or equivalently if every uncountable subset of the domain contains two elements which are bounded.   The relation $\mathbf{A}$ has  \emph{calibre $\omega_1$} if every uncountable subset of the domain contains an uncountable subset which is bounded.

\subsubsection{Tukey Morphisms}
A \emph{(Tukey) morphism} from a relation $\mathbf{A}=(A_-,A_+,A)$ to another relation $\mathbf{B}=(B_-,B_+,B)$ is a pair $(\psi_-,\phi_+)$ of functions such that (i) $\psi_-: B_- \to A_-$,  (ii) $\phi_+: A_+ \to B_+$,  and (iii)  $\psi_-(x) A y \implies x B \phi_+(y)$, where $x \in B_-$ and $y \in A_+$. 

If $(\psi_-,\phi_+)$ is a morphism then $\phi_+$ carries cofinal sets of $\mathbf{A}$ to cofinal sets of $\mathbf{B}$, while $\psi_-$ carries unbounded sets of $\mathbf{B}$ to unbounded sets of $\mathbf{A}$.  
Call a function $\phi_+: A_+ \to B_+$  an \emph{upper morphism} (from $\mathbf{A}$ to $\mathbf{B}$) if it carries cofinal sets to cofinal sets. Note in this case that $\cof \mathbf{A} \ge \cof \mathbf{B}$. 

Call a function $\psi_-: B_- \to A_-$ a \emph{lower morphism} if it carries unbounded sets to unbounded sets. Note in this case that if $\mathbf{A}$ is ccc (or calibre $\omega_1$, or $\sigma$-$\aleph_0$-bounded, or indeed any chain condition), then $\mathbf{B}$ has the same chain condition. 
We know \cite{FG_Tukey_thy} that if $\phi_+$ is an upper morphism then there is a $\psi_-$ such that $(\psi_-,\phi_+)$ is a morphism, and if $\psi_-$ is a lower morphism then there is a $\phi_+$ such that $(\psi_-,\phi_+)$ is a morphism.  

When there is a morphism from relation $\mathbf{A}$ to $\mathbf{B}$, or equivalently an upper morphism, or a lower morphism, we write,  $\mathbf{A} \geT \mathbf{B}$. The \emph{Tukey order}, $\geT$, is transitive and reflexive. Setting $\mathbf{A} \eqT \mathbf{B}$ when $\mathbf{A} \geT \mathbf{B}$ and $\mathbf{B} \geT \mathbf{A}$ gives an equivalence relation, and we say two relations have the same \emph{Tukey type} if $\mathbf{A} \eqT \mathbf{B}$.

\subsubsection{Basic Results on $\mathbf{N}$ and $\mathbf{B}$}

We record here some useful results from \cite{FG_BN1} on the  network and base relations of sums and products.

\begin{lem}\label{l:sums}
    Let $\{X_\lambda : \lambda \in \Lambda\}$ be a family of spaces. 
    
    Then $\Nrel{\bigoplus_\lambda X_\lambda} \te \sum_\lambda \Nrel{X_\lambda}$ and $\mathbf{B}(\bigoplus_\lambda X_\lambda) \te \sum_\lambda \mathbf{B}(X_\lambda)$.
\end{lem}

\begin{lem}\label{l:prods}
For any spaces $X$, and $Y$, $\Nrel{X}\times
\Nrel{Y}\te \Nrel{X\times Y}$ and $\mathbf{B}(X)\times
\mathbf{B}(Y)\te \mathbf{B}(X\times Y)$. \end{lem}

\subsection{Topology} Our topological notation and terminology is fairly standard. See Engelking, \cite{Eng}, for example. All example spaces are $T_1$ and regular, in fact Tychonoff. By `compact' we mean `compact and Hausdorff'. Where we want to make the topology clear we write $D(S)$ for the discrete topology on a set $S$. Finite sets are assumed to have the discrete topology, and we usually don't use the $D(\cdot)$ notation in that case.

We make two simple observations about weakly separated families. These will be used repeatedly and without further comment in the sequel. 
Recall that a family of points and open neighborhoods, $\{(x_\alpha,U_\alpha) : \alpha \in \kappa\}$, in a topological space $X$  is weakly separated if for all $\alpha \ne \beta$ we have $x_\alpha \notin U_\beta$ or $x_\beta \notin U_\alpha$. 

First note that if for any distinct $\alpha$ and $\beta$ we have $x_\alpha=x_\beta$ then the family is immediately not weakly separated. Without loss of generality, then, we may assume $x_\alpha \ne x_\beta$ if $\alpha \ne \beta$. 
Second, if $X$ is a subspace of another space, say $Z$, then we may assume that the $U_\alpha$ are open in $Z$, not just $X$.

\section{Powers and Function Spaces}\label{sec:powers}

\subsection{The Network and Base Structures of Powers}

\begin{lem}\label{l:power}
    For any non-trivial space $X$ and infinite cardinal $\kappa$, we have 
        $\Nrel{X^\kappa} \eqT \Nrel{(\bigoplus_n X^n)\times D(\kappa)} \eqT (\sum_n \Nrel{X^n})\times (\kappa,=)$ and $\Brel{X^\kappa} \eqT \Brel{(\bigoplus_n X^n)\times D(\kappa)}  \eqT (\sum_n \Brel{X^n})\times (\kappa,=)$.
\end{lem}
\begin{proof} Observe that the claim about the sums follows from Lemmas~\ref{l:sums} and~\ref{l:prods}. 
    As $X$ is non-trivial it contains at least two points, so $X^\kappa$ contains a  discrete subspace of size $\kappa$. Hence $(\bigoplus_n X^n)\times D(\kappa)$ embeds in $X^\kappa$, and both 
     $\Nrel{X^\kappa} \geT \Nrel{(\bigoplus_n X^n)\times D(\kappa)}$ and $\Brel{X^\kappa} \geT \Brel{(\bigoplus_n X^n)\times D(\kappa)}$.

Note that $(\bigoplus_n X^n)\times D(\kappa)$ 
is homeomorphic to $Z=\bigoplus \{ X^F : F \in [\kappa]^{<\omega}\}$, and for the converse we show $\Nrel{Z} \geT \Nrel{X^\kappa}$ and $\Brel{Z} \geT \Brel{X^\kappa}$. 
For any subset $F$ of $\kappa$, denote by $\pi_F$ the projection map from $X^\kappa$ to $X^F$. 
Take any $\vec{x}$ in $X^\kappa$ and basic open neighborhood, $U=\pi_F^{-1} \prod_{\alpha \in F} U_\alpha$, where $F$ is a finite subset of $\kappa$ and each $U_\alpha$ is open in $X$.  
Set $\psi_-(\vec{x},U) = (\pi_F(\vec{x}), \prod_{\alpha \in F} U_\alpha)$. 
While for $N \subseteq X^F$ set $\phi_+(N)=\pi_F^{-1} N$ (for other subsets $N$ of $\bigoplus_n \{ X^F : F \in [\kappa]^{<\omega}\}$ the value of $\phi_+(N)$ is irrelevant). 
Note that if $N$ is open in $X^F$ then $\phi_+(N)$ is open in $X^\kappa$. 
Suppose $\psi_-(\vec{x},U)bN$, where $U=  \pi_F^{-1} \prod_{\alpha \in F} U_\alpha$ is basic open as above; or, unpacking, $\pi_F(\vec{x}) \in N \subseteq \prod_{\alpha \in F} U_\alpha$. 
Evidently $\vec{x}$ is in $\phi_+(N)=\pi_F^{-1} N$, 
and $\phi_+(N)=\pi_F^{-1} N \subseteq \pi_F^{-1} \prod_{\alpha} U_\alpha$, in other words $(\vec{x},U)b\phi_+(N)$, as required of a Tukey morphism.
\end{proof}

\subsection{The Network Structures $\Nrel{X}$ and $\Nrel{C_p(X)}$}

Arhangel'ski\u{\i} showed that the network weight of a space and its function space coincide. 
While Velichko, \cite{Vel}, and Zenor, \cite{Zen}, connected cardinal invariants of the countable power of a space with the countable power of its function space. The next result sets up a related Tukey equivalence for the network relation. 

\begin{prop}\label{pr:XomCpom} Let $X$ be a non-trivial Tychonoff space. Then
   \[\Nrel{X^\omega} \eqT \Nrel{\bigoplus_{n \in \mathbb{N}} X^n} \eqT \Nrel{\bigoplus_{n\in \mathbb{N}} C_p(X)^n} \te \Nrel{C_p(X)^\omega}.\]
\end{prop}

\begin{proof} Fix the space $X$. 
For any space $Z$, define $Z^\ast = \bigoplus_n (Z^n \times D(\omega))$, and observe it is homeomorphic to $(\bigoplus_n Z^n) \times D(\omega)$ and it embeds in $\bigoplus_n Z^n$. 
Hence, applying Lemma~\ref{l:power}: (i) all of $\Nrel{X^\omega}$, $\Nrel{X^\ast}$ and $\Nrel{\bigoplus_n X^n}$ are Tukey equivalent and (ii) all of $\Nrel{C_p(X)^\omega}$, $\Nrel{C_p(X)^\ast}$ and $\Nrel{\bigoplus_n C_p(X)^n}$ are Tukey equivalent. 
In particular, the first and third claimed Tukey equivalents hold.

It remains to verify that $\Nrel{\bigoplus_{n \in \mathbb{N}} X^n} \te \Nrel{\bigoplus_{n\in \mathbb{N}} C_p(X)^n}$. 
We will show that, for any space $Z$, we have  $\Nrel{Z^\ast} \geT \Nrel{C_p(Z)}$. 
Since $Z^\ast$ is homeomorphic to $(Z\times D(\omega))^\ast$, while $C_p(Z)^\omega$ is homeomorphic to $C_p(Z\times D(\omega))$, we deduce that $\Nrel{Z^\ast} \geT \Nrel{C_p(Z)^\omega}$. 
Taking $Z=X$ we see $\Nrel{\bigoplus_n X^n} \geT \Nrel{C_p(X)^\omega}$, the first  direction for the claimed Tukey equivalence.   
Taking $Z=C_p(X)$ we have $\Nrel{\bigoplus_n C_p(X)^n} \geT \Nrel{\left(C_p(C_p(X))\right)^\omega}$. 
Since $X$ embeds in $C_p(X)$, the power $X^\omega$ embeds in $\left(C_p(C_p(X))\right)^\omega$, and it follows that $\Nrel{\bigoplus_n C_p(X)^n} \geT \Nrel{X^\omega}$, the second direction for the  claimed Tukey equivalence.

\smallskip

 Take any space $Z$. We show $\Nrel{Z^\ast} \gtq \Nrel{C_p(Z)}$.   Fix a countable base, $\mathcal{B}$, for $\mathbb{R}$. 
Note that $Z^*$  is homeomorphic to $\bigoplus \{ Z^n \times \{\vec{B}\} : n \in \mathbb{N}, \vec{B} \in \mathcal{B}^n\}$, and we work in this space.
        Observe that the collection of all sets, $B(\vec{z},\vec{B})$,  is a base for $C_p(Z)$, where $\vec{z}=(z_1,\ldots,z_n) \in Z^n$, $\vec{B}=(B_1,\ldots,B_n) \in \mathcal{B}^n$ and  
    $B(\vec{z},\vec{B}) = \{ g \in C(Z) :   g(z_i) \in B_i,$ for  $1\le i \le n\}$. 

We first define $\psi_-$. 
Take any point and neighborhood pair, $P$, in $C_p(Z)$, we may suppose the open set is basic, so $P=(f, B(\vec{z},\vec{B}))$ (and note we have $f(z_i) \in B_i$ for $i=1,\ldots,n$). 
By continuity of $f$, pick pairwise disjoint open $U_1,\ldots,U_n$ such that, for each $i$, we have  $z_i \in U_i$ and $f(U_i) \subseteq B_i$. Set 
\[\psi_-(P)=((z_1,\ldots,z_n,B_1,\ldots,B_n), U_1 \times U_2 \times \cdots \times U_n \times \{\vec{B}\}).\]

Now we define $\phi_+$. But note that we only have restrictions on $\phi_+(N)$ for $N$ such that $\psi_-(f, B(\vec{z},\vec{B}))bN$, in other words, when $(z_1,\ldots,z_n,B_1,\ldots,B_n) \in N$ and $N \subseteq U_1 \times \cdots U_n \times \{\vec{B}\}$. 
In this case we can write $N=N' \times \{\vec{B}\}$ where $\vec{z} \in N' \subseteq Z^n$. 
So for $N=N' \times \{\vec{B}\}$ set 
\[\phi_+(N) = \{ g \in C(Z) : \text{for } 1\le i \le n, \ g(\pi_i(N')) \subseteq B_i\},\]
and otherwise set $\phi_+(N)$ to be arbitrary. 

Suppose $\psi_-(P)bN$ where $P=(f, B(\vec{z},\vec{B}))$. We   verify that $Pb\phi_+(N)$, in other words,  (1) $f \in \phi_+(N)$ and (2) $\phi_+(N) \subseteq B(\vec{z},\vec{B})$. 
For (1), we have $N' \subseteq U_1 \times \cdots U_n$, so $\pi_i(N') \subseteq U_i$ for each $i$, and by choice of the $U_i$, $f(U_i) \subseteq B_i$.
For (2), suppose $g$ is such that for each $i$ we have $g(\pi_i(N')) \subseteq B_i$, then note $z_i \in \pi_i(N')$, and hence $g \in B(\vec{z},\vec{B})$. 
\end{proof}

The countable case of Velichko's theorem states that $X^\omega$ is hereditarily Lindel\"{o}f if and only if $C_p(X)$ is hereditarily separable. 
This suggests that $\Nrel{X^\omega}$ might be Tukey equivalent to $\Nrel{C_p(X)}$. We have one direction, by Proposition~\ref{pr:XomCpom}, $\Nrel{X^\omega} \geT \Nrel{C_p(X)^\omega} \geT \Nrel{C_p(X)}$, but we ask:
\begin{qu}
    Is it true that for every space $X$ we have $\Nrel{C_p(X)} \geT \Nrel{X^\omega}$?
\end{qu}
This is supported by the fact that $\nw{X}=\nw{X^\omega}=\nw{C_p(X)}$, and would imply not only that $C_p(X)$ is hereditarily good if and only if $X^\omega$ is hereditarily good, but that $\Nrel{X^\omega}$ and $\Nrel{C_p(X)}$ share \emph{all} calibres and other chain conditions. 
As a counter-point, it is currently open whether $C_p(X)$ hereditarily Lindel\"{o}f implies $X^\omega$ hereditarily separable. We establish the following weaker result which, nonetheless, gives the desired corollary that $\Nrel{X^\omega}$ and $\Nrel{C_p(X)}$ share all calibres and most other chain conditions. 

\begin{thm}\label{th:XomCp} Let $\kappa=\cel \Nrel{C_p(X)} = hg(C_p(X))$. Then 
    \[\Nrel{C_p(X)} \times (\kappa,=) \geT \Nrel{X^\omega}.\]
\end{thm}
To see this does yield the correspondence between calibres we can use the following general Tukey result.
\begin{lem}
    If $\rel{A}$ has calibre $(\kappa^+,\lambda,\mu)$ then $(\kappa,=)\times \rel{A}$ also has calibre $(\kappa^+,\lambda,\mu)$. 

    If $\rel{A}$ is  $\kappa$-$(\lambda,\mu)$ bounded (resp.  $\kappa$-$\lambda$ bounded) then $(\kappa,=)\times \rel{A}$ is also $\kappa$-$(\lambda,\mu)$ bounded (resp.  $\kappa$-$\lambda$ bounded). 
\end{lem}
\begin{cor}
    Let $X$ be a space. Then

    1. $C_p(X)$ is hereditarily good if and only if $X$ is strongly hereditarily good.

    2.   $\Nrel{X}$ is calibre $(\omega_1,\omega_1,2)$ (respectively, calibre $\omega_1$, or any productive calibre) if and only if 
    $\Nrel{C_p(X)}$ has the same calibre.

    3. $\hg{C_p(X)}=\hg{X^{\omega}}$.
\end{cor}

The next lemma allows us to use a divide-and-conquer approach to Theorem~\ref{th:XomCp}. Let us note here that if $\rel{A}_\alpha=\rel{A}$ for all $\alpha$ in $\kappa$, then $\sum_\alpha \rel{A}_\alpha \te \rel{A} \times (\kappa,=)$. 
\begin{lem}\label{l:dec_rel}
    Let $\rel{B}=(B_-,B_+,B)$. Suppose $B_-=\bigcup_{\lambda\in \Lambda} S_\lambda$. Write $\textbf{B}_\lambda=(S_\lambda,B_+,B)$. Then $\sum_\lambda \rel{B}_\lambda \geT \rel{B}$. 

    Hence if for each $\lambda$, $\rel{A}_\lambda \geT \rel{B}_\lambda$ then $\sum_\lambda \rel{A}_\lambda \geT \rel{B}$.
\end{lem}
\begin{proof} For the first claim, define $\phi_+:\sum_\lambda B_+ \to B_+$ by $\phi_+(y)=y$, and $\psi_-:B_- \to \sum_\lambda S_\lambda$ by $\psi_-(x)$ is the copy of $x$ in the domain of $\rel{B}_{\lambda_x}$ where $\lambda_x$ is chosen so $x$ is in $S_{\lambda_x}$. Then these are easily seen to be a Tukey pair.

    The second claim follows from the first, and $\geT$ transitive, since from $\textbf{A}_\lambda \geT \textbf{B}_\lambda$ for all $\lambda$  we clearly have $\sum_\lambda \textbf{A}_\lambda \geT \sum_\lambda \textbf{B}_\lambda$.    
\end{proof}

Network (and base) relations naturally decompose via subspaces. Let $A$ be a subspace of $X$, and define $\Nrel{A,X}$ to be $(Nbds(A,X),\mathbb{P}'(X),b)$ where $Nbds(A,X)=\{(x,U) : x \in A, (x,U) \in Nbds(X)\}$. 
\begin{lem}\label{l:dec_ss}
    If $A$ is a subspace of $X$ then $\Nrel{A} \te \Nrel{A,X}$.
\end{lem}
\begin{proof}
    For $\geT$ set $\phi_+(N)=N$. For $\leT$ set $\phi_+(N)=N\cap A$.
\end{proof}

The remaining ingredient for the proof of Theorem~\ref{th:XomCp} is to be able to construct certain well controlled functions on our space.
\begin{lem}\label{l:good_fn}
    Let $X$ be a space. Suppose $T_1,\ldots,T_n$ and $U_1,\ldots,U_n$ are cozero sets with $\cl{U_i} \subseteq T_i$, for all $i$, and the $T_i$'s pairwise disjoint. 
    Take any $x=(x_1,\ldots,x_n)$ in $U_1 \times \cdots \times U_n$ and open neighborhood, $V_1\times\cdots\times V_n$ of $x$, where $V_i \subseteq U_i$, for all $i$.

    Then there is an $f_-$ in $C_p(X)$ and open $W_1,\ldots, W_n$ so that, for all $i$:

     (i) $x_i \in W_i \subseteq V_i$, (ii) $f_-(x_i)=i-1/2$ and
     \[\text{for all }x' \in U_i, \ x'\in W_i \iff f_-(x') \in (i-3/4,i-1/4).\ \]   
\end{lem}
\begin{proof}
    Fix the $T_1,\ldots,T_n$ and $U_1,\ldots,U_n$. As these sets are cozeros we can find, for each $i$, continuous $g_i:X\to [0,1]$ which is $0$ outside $T_i$, $1$ on $\cl{U_i}$, and otherwise takes on values in $(0,1)$. 

    Now take any $x=(x_1,\ldots,x_n)$ and $V_1,\ldots,V_n$, as above. 
    For each $i$, pick continuous $h_i:X\to [0,1]$ so that $h_i$ is $0$ outside $V_i$ and $h_i(x_i)=1$.

    For each $i$, set $f_i=(i-1)g_i+(1/2)h_i$, and let $W_i=f_i^{-1} (i-3/4,i-1/4)$.  
    Then $f_i$ satisfies: $f_i(x_i)=i-1/2$, $f_i$ is zero outside $T_i$, and $f_i^{-1} (i-3/4,i-1/4)=W_i$. Now $f_-=f_1+\cdots+f_n$ is as required. 
\end{proof}

\begin{proof}[Proof of Theorem~\ref{th:XomCp}]
    Fix the space $X$ and set $\kappa=\cel \Nrel{C_p(X)}=\hg{C_p(X)}$. As $\Nrel{X^\omega}\te \Nrel{\bigoplus_m X^m}$, it suffices to show $\Nrel{C_p(X)} \times (\kappa,=) \geT \Nrel{\bigoplus_m X^m}$. Now we identify a cover, $\mathcal{S}$, of $\bigoplus_m X^m$ of size no more than $\kappa$. 
    We show below that for each member, $S$ say, of the cover that $\Nrel{C_p(X)} \geT \Nrel{S}$. 
    Then the claim follows from Lemmas~\ref{l:dec_rel} and~\ref{l:dec_ss}. 

    Clearly it suffices to show how to cover each $X^m$. Fix $m$. 
    For every equivalence relation, $\sim$, on $\{1,\ldots,m\}$, let $X^m_\sim=\{(x_1,\ldots,x_m) \in X^m:x_i=x_j \iff i \sim j\}$. The $X^m_\sim$ form a finite partition of $X^m$. Note that each $X^m_\sim$ is naturally homeomorphic to $X^{(n)}=X^n_=$ for some $n$ (the number of $\sim$ equivalence classes). We identify $X^m_\sim$ with $X^n$, and observe that it now suffices to find, for a fixed $n$, a cover of $X^{(n)}$, say $\mathcal{S}_n$, of size no more than $\kappa$ so that for each $S$ in the cover $\Nrel{C_p(X)} \geT \Nrel{S}$. 

    For each $x=(x_1,\ldots,x_n)$, we can find cozero sets, $T_1^x,\ldots,T_n^x$, $U_1^x,\ldots,U_n^x$ where $x_i \in U_i^x \subseteq \cl{U_i^x} \subseteq T_i^x$ and $T_1^x,\ldots,T_n^x$ are pairwise disjoint.  
    From the open cover, $\{U_1^x\times\cdots\times U_n^x : x \in X^{(n)}\}$, 
    as $\kappa=\hg{C_p(X)} \ge \hd{C_p(X)}$, by Velichko's theorem, $\hL{X^n}\le \kappa$, and we can extract a subcover of size no more than $\kappa$, this is the desired cover $\mathcal{S}_n$.

    To complete the proof we need to show, for a fixed $n$, and $U_1\times\cdots U_n$ (and corresponding $T_1\times\cdots\times T_n$) from $\mathcal{S}_n$, we have $\Nrel{C_p(X)} \geT \Nrel{U_1\times\cdots U_n}$. 
Define $\phi_+:\mathbb{P}'(C_p(X)) \to \mathbb{P}'(U_1\times\cdots U_n)$ by
\begin{equation}
    \label{eq:phi_+}
\phi_+(N) = \prod_{i=1}^n\{x' \in U_i : \text{ for all }f'\in N, \ f'(x') \in (i-3/4,i-1/4)\}
\end{equation} 
Take any $x=(x_1,\ldots,x_n)$ in $U_1\times \cdots \times U_n$ and (basic) open neighborhood, $V=V_1\times\cdots\times V_n$ of $x$. 
By Lemma~\ref{l:good_fn} to get $f_-$ in $C_p(X)$ and basic open neighborhood, $W_1\times\cdots\times W_n$, of $x$ contained in $V_1\times\cdots\times V_n$
 so that   
 \begin{equation} 
 f_-(x_i)=i-1/2 \text{ and }\forall x' \in U_i, \ x'\in W_i \iff f_-(x') \in (i-3/4,i-1/4) \label{eq:star}  
\end{equation}     
     Define $\psi_-$, from (basic) neighborhood pairs in $U_1\times\cdots U_n$ to neighborhood pairs in $C_p(X)$, 
     by $\psi_-(x,V_1\times\cdots\times V_n)=(f_-,B(f_-,\{x_1,\ldots,x_n\},1/4))$.    

We verify $\psi_-, \phi_+$ are a Tukey morphism pair. Suppose $\psi_-(x,V_1\times\cdots\times V_n) b N$, 
so $f_- \in N \subseteq B(f_-,\{x_1,\ldots,x_n\},1/4)$. We show $(x_1,\ldots,x_n) \in \phi_+(N) \subseteq V_1\times\cdots\times V_n$ (i.e. $(x,V) b \phi_+(N)$).

As $f_- \in N$ and $\phi_+(N) \subseteq U_1\times\cdots\times U_n$, by \eqref{eq:phi_+}, 
\[\text{if } (x_1',\ldots,x_n') \in \phi_+(N) \text{ then } x_i'\in U_i \text{ and } f_-(x_i') \in (i-3/4,i-1/4), \ \forall i
\]
 hence, by \eqref{eq:star}, for each $i$ we have $x_i' \in W_i$, so $(x_1',\ldots,x_n') \in V_1\times\cdots\times V_n$. Thus $\phi_+(N) \subseteq V_1\times\cdots\times V_n$, as required.

 As $N \subseteq B(f_-,\{x_1,\ldots,x_n\},1/4)$, if $f'$ is in $N$, then, for each $i$, we have $|f'(x_i)-f_-(x_i)|<1/4$, and since $f_-(x_i)=i-1/2$ (see \eqref{eq:star}), we have $f'(x_i) \in (i-3/4,i-1/4)$; and from \eqref{eq:phi_+} we see $(x_1,\ldots,x_n) \in \phi_+(N)$, as required.   
\end{proof}

\section{ZFC Examples and Antichains}\label{sec:zfc_exs}

It is unknown if there is a \textsc{ZFC} example of a regular, hereditarily good space which is not cosmic. Here we show that if we move one cardinal up there are many examples. These give large Tukey antichains of the network and base relations. The examples come from strong colorings.

\subsection{Spaces from Colorings}
Let $\kappa$ be a regular uncountable cardinal. For any finite subset $a$ of $\kappa$ write in increasing order, $a=\{a_1,\ldots,a_n\}$. 
Shelah's principle $\Przero(\kappa,\kappa,2,\omega)$ states that there is a coloring $c:[\kappa]^2 \to \{0,1\}$ such that for every $k$ in $\omega$, every $\kappa$-sized pairwise disjoint collection $\mathcal{A} \subseteq [\kappa]^k$, and every $h:\{1,\ldots,k\}^2 \to 2$, there are $a, b$ from $\mathcal{A}$ with $\max a < \min b$ such that $c(\{a_i,b_j\}) = h(i,j)$ for all $i,j$. 

We can replace the coloring with a \emph{tidy} version.
\begin{lem}\label{l:tidyc}
    If $\kappa$ is a regular uncountable cardinal and $\Przero(\kappa,\kappa,2,\omega)$ holds then there is a coloring $c^*:[\kappa]^2 \to \{0,1\}$ as above such that for all $\alpha \ne \beta$ there is a $\gamma$ so that $c^*(\{\alpha,\gamma\}) \ne c^*(\{\beta,\gamma\})$.
\end{lem}
\begin{proof} Let $c$ be a coloring as in $\Przero(\kappa,\kappa,2,\omega)$. 
    Define an equivalence relation $\sim$ on $\kappa$ by $\alpha \sim \beta$ if and only if $c(\{\alpha,\gamma\}) = c(\{\beta,\gamma\})$ for all $\gamma\notin \{\alpha,\beta\}$. 

    If some $\sim$-equivalence class had $\kappa$-many members, then we can form a pairwise disjoint $\kappa$-sized family $\mathcal{A}=\{ \{\alpha_\xi < \beta_\xi\} : \xi \in \kappa\}$ of doubletons from this class. 
    But now an application $\Przero(\kappa,\kappa,2,\omega)$ with $h$ satisfying $h(1,1)=0$ and $h(2,1)=1$, gives $\xi < \zeta$ with $\beta_\xi < \alpha_\zeta$, $c(\{\alpha_\xi,\alpha_\zeta\})=0$ but $c(\{\beta_\xi,\alpha_\zeta\})=1$, contradicting $\alpha_\xi \sim \beta_\xi$.

    Thus we can find a subset $S$ of $\kappa$ where $|S|=\kappa$ and no two distinct elements of $S$ are $\sim$-equivalent. Now $S$ is order isomorphic to $\kappa$ and, under that order isomorphism, $c$ restricted to $S$ gives the desired $c^*$ on $\kappa$.
\end{proof}

Fix for this section a $c:[\kappa]^2\to 2$ as in the definition of $\Przero(\kappa,\kappa,2,\omega)$. 
Define for $\alpha$ in $\kappa$ and $i=0,1$, $x_\alpha^i: \kappa \to \{0,1\}$ by $x_\alpha^i(\beta)$ to be $i$ when $\alpha=\beta$ and otherwise $c(\{\alpha,\beta\})$. 
Let, for $i=0,1$,  $X_i=\{x_\alpha^i : \alpha \in \kappa\}$,  and $X_{0,1}=X_0 \cup X_1$, each  considered as a subspace of $\{0,1\}^\kappa$. 
(The results of this section do not require $c$ to be tidy. But if $c$ is tidy then the natural maps between $X_i$ and $\kappa \times \{i\}$, namely $x_\alpha^i \leftrightarrow (\alpha,i)$, are bijections. This is useful for Section~\ref{sec:hyper}.)

More generally, for any $t:\kappa \to \{0,1\}$, define 
$x^{t}_\alpha$ by $x^t_\alpha=x_{\alpha}^{t(\alpha)}$ in $X_{t(\alpha)}$, and let $X_{t}=X=\{f_\alpha : \alpha \in \kappa\}$ considered as a subspace of $X_{0,1}$.

Call any pair $x_\alpha^0$ and $x_\alpha^1$ \emph{twins}. 
A tuple in $X_{0,1}^n$ is \emph{twin-free} if no two components are twins. A subset $S$ of $X_{0,1}^n$ is \emph{twin-free} if every member of $S$ is twin-free.

\begin{prop}\label{pr:X01} \ 

(i) For  distinct $t,t':\kappa \to \{0,1\}$ the subspace $\{(x_{\alpha}^t,x_{\alpha}^{t'}) : \alpha \in \Delta\}$ is discrete via $U_\alpha \times U_\alpha'$, where $\Delta = \{\alpha : t(\alpha) \ne t'(\alpha)\}$, and $U_\alpha=\{x_\beta^i : x_{\beta}^i(\alpha)=t(\alpha)\}$ and $U'_\alpha=\{x_{\beta}^i : x_{\beta}^i(\alpha)=t'(\alpha)\}$.

(ii) For every $n\ge 1$, the twin-free tuples in $X_{0,1}^n$ form a subspace with no weakly separated subspace of size $\kappa$.
\end{prop}

\begin{proof} For (i), if distinct $\alpha,\alpha'$ are from $\Delta$ and $(x^{t}_\alpha,x^{t'}_\alpha)$ is in $U_{\alpha'}\times U'_{\alpha'}$, then $c(\{\alpha,\alpha'\})=x^{t}_\alpha(\alpha')=t(\alpha') \ne t'(\alpha')=c(\{\alpha,\alpha'\})$ -- impossible.

Now we show (ii). 
Fix $n \ge 1$. For any $\vec{s}$ in $X_{0,1}^n$ write $s_k$ for the $k$th component of $\vec{s}$, and fix, for each $k$, $\alpha_k^s$ and $i_k^s$ so that $s_k=x_{\alpha_k^s}^{i_k^s}$. 
For any $\vec{s}$ and finite $F \subseteq \kappa$ let $B(\vec{s},F)=\{ \vec{t} \in X_{0,1}^n : t_k \restriction F = s_k \restriction F\}$. These form a neighborhood base for $\vec{s}$ in $X_{0,1}^n$. 

For a contradiction, suppose $S$ is a twin-free weakly separated subspace of $X_{0,1}^n$ of size $\kappa$. For $\vec{s}$ in $S$ fix finite $F_s \supseteq \{\alpha_1^s,\ldots,\alpha_n^s\}$ so that the $U_s=B(\vec{s},F_s)$ satisfy: for distinct $\vec{s},\vec{t}$ from $S$ we have $\vec{t} \notin U_s$ or $\vec{s} \notin U_t$. 

Applying the pigeon hole principle and $\Delta$-system lemma we may suppose the $F_s$ form a $\Delta$-system with root $R$, we can write $G_s=F_s \setminus R =\{\gamma_1^s < \cdots < \gamma_m^s\}$ and 
for a fixed $(i_1,\ldots,i_n)$, partition $P_R \cup P_G$ of $\{1,\ldots,n\}$, elements $\delta_k \in R$ for $k \in P_R$, $\theta : P_G \to \{1,\ldots,m\}$, $\tau : [m]^2 \to \{0,1\}$ and $\sigma: R \times \{1,\ldots,m\} \to \{0,1\}$ we have for all $s$ from $S$: 
(a) $s_k$ is $x_{\rho_k}^{i_k}$ for $k \in P_R$ and 
is $x_{\gamma_{\theta(k)}^s}^{i_k}$ for $k \in P_G$, (b) $c(\{\gamma_p^s,\gamma_q^s\}) = \tau (p,q)$ for $p \ne q$, and (c) $c(\{\rho,\gamma_p^s\})=\sigma(\delta,\rho)$ for $\rho$ from $R$.

Note that, by twin-freeness of $S$, if $k,\ell \in P_G$ and $\theta(k)=\theta(\ell)$ then $i_k=i_{\ell}$. 
(If $s \in S$, $\alpha=\gamma_{\theta{k}}^s$ then by (a) $s_k=x_{\alpha}^{i_k}$ 
and $s_{\ell}=x_{\alpha}^{i_\ell}$ and twin-freeness says $i_k=i_{\ell}$.) 
It follows that $h: \{1,\ldots,m\}^2 \to \{0,1\}$ given by $h(p,q)=\tau(\{p,q\})$ for $p \ne q$, $h(p,p)=i_k$ if $p=\theta(k)$ for some $k$ from $P_G$, and is otherwise $0$, is \emph{well-defined}. 
Observe $h$ is symmetric ($\tau$ is defined on unordered pairs), and (d) for all $s\in S$, $k\in P_G$ and $q$ we have $s_k(\gamma_q^s)=h(\theta(k),q)$.

Applying $\Przero$ to $\mathcal{A}=\{G_s : \vec{s} \in S\}$ we are given $\vec{s},\vec{t}$ from $S$ with $\max G_s < \min G_t$ and $c(\{\gamma_p^s,\gamma_q^t\})=h(p,q)$ for all $p,q$. 
We show $\vec{t} \in U_s$. By symmetry of $h$ it also follows that $\vec{s} \in U_t$ -- contradicting $S$ being weakly separated.

We need $t_k \restriction F_s = s_k \restriction F_s$ for every $k$. If $k$ is in $P_R$ then (a) guarantees $t_k=s_k$ (everywhere). 
Now suppose $k$ is in $P_G$. Let $p=\theta(k)$, so, by (a), $s_k=x_{\gamma_p^s}^{i_k}$ and $t_k=x_{\gamma_p^t}^{i_k}$. Recall $F_s= R \cup G_s$. 
Take any $\rho$ in $R$. Then, by (c), $s_k(\rho)=c(\{\gamma_p^s,\rho\})=\sigma(\rho,p)=c(\{\gamma_p^t,\rho)=t_k(\rho)$, as required. 
Take any $\gamma_q^s$ in $G_s$. As $G_s$ and $G_t$ are disjoint $\gamma_p^s \ne \gamma_p^t$, and so, by symmetry of $h$ and (d),  $t_k(\gamma_q^s)=c(\{\gamma_p^t,\gamma_q^s)=h(q,p)=h(p,q) = s_k(\gamma_q^s)$, as required.
\end{proof}

\subsection{How To Make $\mathbf{B}$- and $\mathbf{N}$- Tukey Antichains}

\begin{lem}
    If $hg(X^2) \le \kappa$ and $\mathbf{B}(X) \geT \Nrel{Y}$ then $hg(X \times Y) \le \kappa$.
\end{lem}
\begin{proof}
    Since $\mathbf{B}(X) \geT \Nrel{Y}$ and $\mathbf{B}(X) \geT \Nrel{X}$, we have
    \[\mathbf{B}(X^2)\te \mathbf{B}(X) \times \mathbf{B}(X) \geT \Nrel{X} \times \Nrel{Y} \te \Nrel{X\times Y}.\]
Hence $hg(X\times Y)=\cel \Nrel{X \times Y} \le \cel \mathbf{B}(X^2) =hg(X^2) \le \kappa.$    
\end{proof}

\begin{lem}
    If $hg(X^\omega) \le \kappa$ and $\mathbf{B}(C_p(X)) \geT \Nrel{C_p(Y)}$ then $hg(X\times Y) \le \kappa$.
\end{lem}
\begin{proof}
    Since $\mathbf{B}(C_p(X)) \geT \Nrel{C_p(Y)}$ we have
    \begin{multline*}\mathbf{B}(C_p(X)^\omega) \times (\kappa,=) \geT \mathbf{B}(C_p(X)) \times \mathbf{B}(C_p(X)) \times (\kappa,=) 
     \\ \geT \Nrel{C_p(X)}\times (\kappa,=) \times \Nrel{C_p(Y)} \times (\kappa,=) \\
    \geT \Nrel{X} \times \Nrel{Y} \te \Nrel{X\times Y}.
    \end{multline*}
Hence $hg(X\times Y)=\cel \Nrel{X \times Y} \le \cel \mathbf{B}(C_p(X)^\omega) =hg(X^\omega) \le \kappa.$ 
\end{proof}

Noting that if $\mathbf{B}(Y) \not\geT \Nrel{Z}$ then we have both $\mathbf{B}(Y) \not\geT \mathbf{B}(Z)$ and $\Nrel{Y} \not\geT \Nrel{Z}$ (and likewise if we replace $Y$ by $C_p(Y)$ and $Z$ with $C_p(Z)$), from the preceding two lemmas we deduce a criterion for a family of spaces to yield Tukey antichains. 
\begin{thm}\label{th:T_anti}
    Let $\mathcal{X}$ be a family of spaces, and $\kappa$ a cardinal so that, for every $X$ in $\mathcal{X}$ we have $hg(X^\omega) \le \kappa$, but for any pair of (distinct) $Y,Z$ from $\mathcal{X}$ we have $hg(Y \times Z) >\kappa$. 
    
    Then $\{\Nrel{X} : X \in \mathcal{X}\}$, $\{\mathbf{B}(X) : X \in \mathcal{X}\}$,  $\{\Nrel{C_p(X)} : X \in \mathcal{X}\}$ and $\{\mathbf{B}(C_p(X)) : X \in \mathcal{X}\}$ all form antichains in the Tukey order.
\end{thm}

\subsection{The Coloring Examples}

Shelah \cite{Sh572} has shown $\Przero(\aleph_2,\aleph_2,2,\omega)$ is true in \textsc{ZFC}. 
 Todor\v{c}evi\'c \cite{Tod} showed that $\Przero(\aleph_1,\aleph_1,2,\omega)$ holds if $\mathfrak{b}=\omega_1$. 
However, $\Przero(\aleph_1,\aleph_1,2,\omega)$  is false under MA${}_{\omega_1}$.

\begin{thm}\label{th:zfc_hg_gap} \ 

(i) Consistently, there is a $2^{\omega_1}$-sized family of pairwise non-homeomorphic Tychonoff spaces, $\mathcal{X}$, such that each $X$ in $\mathcal{X}$ is  strongly hereditarily good.

(ii) In \textnormal{\textsc{ZFC}},   there is a $2^{\omega_2}$-sized family of pairwise non-homeomorphic Tychonoff spaces, $\mathcal{X}$, such that every $X$ from $\mathcal{X}$ satisfies $hg(X^{\omega_1})=\omega_1 < \omega_2=nw(X)$.

(iii) There is a Tychonoff space $X$ such that $\hg{X} = \omega_1 < \hg{X^2}$.
\end{thm}

\begin{thm}\label{th:hg_anti} \ 

(i) Consistently, there is a $2^{\omega_1}$-sized family of  Tychonoff spaces, $\mathcal{X}$, such that $\{\Nrel{X} : X \in \mathcal{X}\}$, $\{\mathbf{B}(X) : X \in \mathcal{X}\}$,  $\{\Nrel{C_p(X)} : X \in \mathcal{X}\}$ and $\{\mathbf{B}(C_p(X)) : X \in \mathcal{X}\}$ all form antichains in the Tukey order.

(ii) In \textnormal{\textsc{ZFC}},   there is a $2^{\omega_2}$-sized family of  Tychonoff spaces, $\mathcal{X}$, such that $\{\Nrel{X} : X \in \mathcal{X}\}$, $\{\mathbf{B}(X) : X \in \mathcal{X}\}$,  $\{\Nrel{C_p(X)} : X \in \mathcal{X}\}$ and $\{\mathbf{B}(C_p(X)) : X \in \mathcal{X}\}$ all form antichains in the Tukey order.
\end{thm}

\begin{proof}[Proofs of Theorems~\ref{th:zfc_hg_gap} \&~\ref{th:hg_anti}] First note that for every uncountable  $\kappa=\theta^+$ there is a $2^\kappa$-sized family, $\mathcal{F}$, of functions $t:\kappa \to \{0,1\}$ such that $\Delta(t,t')=\{\alpha : t(\alpha)\ne t'(\alpha)\}$ has cardinality $\kappa$, for all distinct $t,t'$ from the family. (This is standard: fix a bijection $b:\kappa^2 \to \kappa$, for every $A \subseteq \kappa$ let $A^*=b(A \times \kappa)$, and consider the family of characteristic functions of all $A^*$.) 

Next observe that, for any $t$, every finite power of $X_t$ is twin-free, so from Proposition~\ref{pr:X01}(ii) every finite power of $X_t$ has $\hg{X_t^n} \le\theta$. 
However, from 
    Proposition~\ref{pr:X01}(i) we see that for distinct  $t,t'$ from $\mathcal{F}$ we see $\hg{X_t \times X_{t'}} > \theta$. And note it follows, since $|X_t|=\kappa \ge \nw{X_t}$, that $\nw{X_t}=\theta^+=\kappa$.

    For part (iii) of Theorem~\ref{th:zfc_hg_gap}, take any two distinct $t,t'$ so that $|\Delta(t,t')|=\kappa$. Let $X=X_t \oplus X_{t'}$, the disjoint union of $X_t$ and $X_{t'}$. Then $\hg{X}=\hg{X_t}+\hg{X_{t'}}\le \theta$, but 
    $\hg{X^2}=\theta^+=\kappa$, as 
    $\kappa=|X|\ge \hg{X^2} \ge \hg{X_t \times X_{t'}}\ge \theta^+$.

Hence, Theorem~\ref{th:T_anti} tells us that   $\{\Nrel{X} : X \in \mathcal{X}\}$, $\{\mathbf{B}(X) : X \in \mathcal{X}\}$,  $\{\Nrel{C_p(X)} : X \in \mathcal{X}\}$ and $\{\mathbf{B}(C_p(X)) : X \in \mathcal{X}\}$ all form antichains in the Tukey order, where $\mathcal{X}=\{ X_t : t \in \mathcal{F}\}$. And, evidently, if two spaces, $X$ and $X'$, are homeomorphic then $\Nrel{X}$ and $\Nrel{X'}$ are Tukey equivalent.   
\end{proof}

Let us note that, up to homeomorphism, there are just $2^\kappa$ spaces with size and weight $\kappa$, so these antichains are of maximal size.

\section{Compact Spaces and Monotonically Normal Spaces}\label{sec:cpt_MN}

\subsection{Monotone Normality}

A space $X$ is monotonically normal if and only if  for every point-neighborhood pair, $(x,U)$, there is an open set $V(x,U)$ such that $x \in V(x,U) \subseteq U$ such that: if $V(x,U)$ and $V(x',U')$ meet then $x$ is in $U'$ or $x'$ is in $U$. 
We show here that every compact, monotonically normal, hereditarily good space is cosmic (so, separable metrizable), but consistently there are monotonically normal, hereditarily good spaces that are not cosmic.

Recall every metrizable space is monotonically normal, as is every linearly ordered topological space (LOTS). LOTS are especially relevant in the compact case because M.E. Rudin proved, \cite{MER}, that every compact monotonically normal space is the continuous image of a compact LOTS. For a LOTS, $L=(L,<_L)$, a \emph{jump} is a pair $(a,b)$ so that $a<b$ and no point of $L$ lies between $a$ and $b$. 
As is well-known a separable LOTS with countably many jumps is second countable.

\begin{thm}\label{th:cptmn}
    Every compact, monotonically normal, hereditarily good space is cosmic.
\end{thm}
\begin{proof}
    Let $K$ be compact, monotonically normal and  hereditarily good. Fix compact LOTS, $L$, and continuous surjection, $f:L \to K$. As observed in \cite{Far}, see Proposition~2 and Lemma~1, we can assume $L$ is separable and $f$ does not collapse jumps (indeed $f$ is irreducible and order-light). We will show that the set, $J$, of jumps in $L$ is countable, and so $L$ is second countable, hence cosmic,  from which is follows its continuous image, $K$, is also cosmic.

    Write $-\infty$ for $\min L$ and $+\infty$ for $\max L$. 
    For each jump, $(a,b)$, in $L$ let $a_+$ to be the $<_L$-minimum point so that $a<a_+$ and $f(a)=f(a_+)$, if such exists, or $+\infty$, otherwise. 
    Fix $D$ a countable dense subset. 
    For each $x$ from $D$ let $J_x$ be all jumps $(a,b)$ such that $x \in (a,a_+)$. Note $J=\bigcup_{x \in D} J_x$, so it suffices to show each $J_x$ is countable.

    To this end, fix $x$ in $D$. For $(a,b)$ in $J_x$ let $U_{(a,b)}= [-\infty,b) \cup (x,+\infty]$, an  open set containing $f^{-1} f(a)$. 
    As $f$ is closed there is an open $V_a$ containing $f(a)$ so that $f^{-1} V_a \subseteq U_{(a,b)}$. The family $\{(f(a),V_a) : (a,b) \in J_x\}$ is weakly separated, because if $(a,b)$ and $(a',b')$ are in $J_x$ with $a<a'$ then $a' \in (a,x)$, which is disjoint from $U_{(a,b)}$, hence  $f(a') \notin V_a$ and $f(a) \ne f(a')$. 
    As $K$ is hereditarily good, it follows the family is countable, and hence $J_x$ is countable.
\end{proof}

Kato, \cite{Kato}, generalizing an example of M.E.~Rudin, \cite{MER2}, showed how to construct  a family of topologies, $\tau_{p,q}$ on the Cantor set, $p^{\omega}$. 
One of these, $\tau_{4,2}$ on $4^{\omega}$, consistently has a subspace which is monotonically normal, hereditarily good but not cosmic. 
Below we use Kato's notation, but only describe the specific topology of interest to us here.

Write $4=\{0,1,2,3\}$. Addition, $+$, is mod $4$. Then $4^{\omega}$ is the Cantor set. Let $4^{<\omega}=\bigcup_n 4^n$. For $s \in 4^{<\omega}$ let $B(s)=\{x \in 4^{\omega} : x \supset s\}$ (a basic open set in the Cantor space). For $s=u^\frown i$ define $L(s)=\bigcup \{ B(u^\frown (i+j)) : j=1,2\}$, and $L(\emptyset)=\emptyset$.  
For $x \in 4^{\omega}$ and $x \supset s \in 4^{<\omega}$, define $L(x;s)=\{x\} \cup \bigcup \{ L(t) : x \supset t \supseteq s\}$. Then $\tau_{4,2}$ has basis all $L(x;s)$. Let $X=(4^{\omega},\tau_{4,2})$. Figure~2 of \cite{Kato} shows a typical $L(x;s)$. 
For any subset $A$ of $4^{\omega}$ write $X_A$ for $A$ considered as a subspace of $X$. 
A subset $A$ of the Cantor space, $4^{\omega}$, is \emph{Luzin} if it is uncountable, and no uncountable subset of it is nowhere dense in $4^{\omega}$ (with the standard topology). Such exist if \textsc{CH} holds.

\begin{lem} Suppose  $A$ is a Luzin subset of the Cantor space $4^{\omega}$. 

(i) The space $X_A$ is hereditarily good.

(ii) However, $\Nrel{X_A}$ is not calibre $\omega_1$, and hence $X_A$ is not cosmic. 
\end{lem}
\begin{proof} For (i), let $S$ be an uncountable subset  of $A$, and for each $x$ in $S$, let $U_x$ be an open neighborhood of $x$ in $X$. We show there are distinct $x$ and $x'$ in $S$ so that  $x \in U_{x'}$ and $x' \in U_{x}$. 

    Passing to basic neighborhoods and applying the pigeonhole principle, we may assume for all $x$ in $S$ we have $U_x=L(x;s)$ (for a fixed $s$).  
    As $S$ is uncountable and $A$ Luzin, there is an $x$ from $S$ so that $S$ is dense in some $B(v)=\bigcup_{j=0}^3 B(v^\frown (i+j))$ where $x \supset v^\frown i$ and $v  \supseteq s$.
    Pick $x' \in S \cap B(v^\frown (i+2))$ (and note $x' \ne x$). 
    Then $x' \in B(v^\frown (i+2)) \subseteq L(x;s)$. So $x \in B(v^\frown i)=B(v^\frown ( (i+2) +2)) \subseteq L(x';s)$. And both required conditions on $x$ and $x'$ hold.

    Towards (ii), for each $x$ in $A$, pick any $s_x \subset x$ and let $U_x=L(x;s_x)$. Take any uncountable subset $S$ of $A$. We show there are distinct $x$ and $x''$ in $S$ so that $x'' \notin U_{x}$. Hence $\Nrel{X_A}$ is not calibre $\omega_1$. 
    
    As above, we may assume for all $x$ in $S$ we have $U_x=L(x;s)$ (for a fixed $s$). 
    As above, $S$ is uncountable and $A$ Luzin, so there is an $x$ from $S$ such that $S$ is dense in some $B(v)=\bigcup_{j=0}^3 B(v^\frown (i+j))$ where $x \supset v^\frown i$ and $v \supseteq s$. In this case pick $x'' \in S \cap B(v^\frown (i+3))$. Then $x'' \notin L(x;s)=U_x$, as required.
\end{proof}

From \cite[Proposition~2.1]{Kato}  $X$ is Hausdorff, zero-dimensional and first countable. While \cite[Corollary~2.4]{Kato} implies $X$ is monotonically normal. Consequently for the next example we may take $X_A$ with $A$ a Luzin set.
\begin{thm}\label{th:mn_not_hg}
    Consistently, in particular if there is a Luzin set, there is a monotonically normal, hereditarily good space that is not cosmic.
\end{thm}

\subsection{Compact Hereditarily Good, Not Cosmic}
Let $A$ be a subset of the Cantor space, $\mathbb{C}=\{0,1\}^
\omega$. For distinct $x,y$ in $\mathbb{C}$ let $\Delta(x,y)$ be the first  $n$ where $x(n) \ne y(n)$. 
For $x$ from $A$ define $f_x: \{0,1\}^\omega \setminus \{x\}\to \{0,1\}$ by $f_x(y)= \Delta(x,y) \pmod{2}$. Note these maps are continuous. Let $K_A$ be the space obtained by resolving, Fedor\v{c}uk style (\cite{Fed}, and see \cite{Wat}) each point of $A$ in the Cantor space into the two point space via the maps, $f_x$. 
Explicitly, $K_A$ has underlying set $(\mathbb{C}\setminus A) \cup A \times \{0,1\}$. 
Write $\pi$ for the projection of $K_A$ onto $\mathbb{C}$. 
Then basic neighborhoods are given by: $B(x,k)=\pi^{-1} \{ y : y \restriction k = x \restriction k\}$ for $x \in \mathbb{C}\setminus A$, and $B((x,i),k) = \{(x,i)\} \cup \pi^{-1} \{y  \ne x : \Delta(x,y) \ge k \, \& \, f_x(y) = i\}$. 
By the general theory of resolutions (and as is easily  verified directly) $K_A$ is compact, Hausdorff, zero-dimensional and first countable. 
We call pairs, $(x,0)$ and $(x,1)$ \emph{twins}. A tuple in $K_A^n$ is \emph{twin-free} if no two components are twins. 

To construct a $K_A$ which is hereditarily good but not cosmic it suffices to take $A$ Luzin. However for the results on hyperspaces we need $K_A$ to have a much stronger property than just `hereditarily good', 
and to ensure this we will take $A$ to be ``super Luzin''. 
It will be convenient to cite results of super Luzin subsets of the Cantor space from \cite{Kun11} and so we use terminology from that text. However Todor\v{c}evi\'c introduced these sets under the name ``strong Luzin'' in \cite{Tod}. 
A subset $B$ of $A^m$ is \emph{spaced} if for all $\vec{x}=(x_1,\ldots,x_m), \vec{y}=(y_1,\ldots,y_m)$ from $B$, and all $i,j$, we have $x_i \ne y_j$ except if $i=j$ and $\vec{x}=\vec{y}$. The set $A$ is \emph{super Luzin} if it is uncountable, and for every $m \ge 1$, no uncountable spaced subset of $A^m$ is nowhere dense in $\mathbb{C}^m$.

\begin{prop}\label{pr:K_A} \ 

(i) If $A$ is uncountable then $K_A$ is not cosmic.

(ii) If $A$ is a super Luzin set then for every $n \ge 1$, no uncountable subspace of the twin-free tuples in $K_A^n$ is weakly separated.
\end{prop}

\begin{proof} For (i), by compactness, if $K_A$ is cosmic then it has a countable base, which we can suppose consists of sets from the specified base. 
Clearly distinct $x$ from $A$ require distinct basic open neighborhoods, and so $A$ must be countable.

Towards (ii), let $S$ be an uncountable set of twin-free tuples in $K_A^n$, and for each $\vec{s}$ in $S$ we have an open neighborhood $U_s$. 
We need to find distinct $\vec{s}$ and $\vec{t}$ from $S$ so that $\vec{s} \in U_t$ and $\vec{t} \in U_s$. 

Passing to basic neighborhoods, and applying the pigeonhole principle and  $\Delta$-system lemma 
we may make the following assumptions.
The $U_s$ are the product of basic neighborhoods, $B(\cdot,k)$, of the components of $\vec{s}$, with $k$ fixed. The sets $F_s=\pi[\{s_1,\ldots,s_n\}]$, for $\vec{s}=(s_1,\ldots,s_n)$ in $S$, are distinct for distinct $\vec{s}$, and form a $\Delta$-system with root $R$. 
There is an $I \subseteq \{1,\ldots,n\}$ so that, for all $(s_1,\ldots,s_n)$ from $S$, $\pi(s_i) \in R$ if and only if $i \in I$, and 
for all $(s_1,\ldots,s_n)$ and $(t_1,\ldots,t_n)$ from $S$,  $s_i=t_i$ for $i \in I$. 
For all $\vec{s}$ from $S$, we can write $G_s=F_s \setminus R=\{z_1^s,\ldots,z_m^s\}$, and have a fixed map $e$ from $\{1,\ldots,n\} \setminus I$ onto $\{1,\ldots,m\}$, with $\pi(s_i)=z_{e(i)}^s$. 
(In the next step we apply twin-freeness of $\vec{s}$ from $S$ to get unique representatives.) 
There is a partition of $\{1,\ldots,m\}=P_A \cup P_{\mathbb{C}\setminus A}$ and a $\vec{i}=(i_p)_{p \in P_A}$, so that, for all $\vec{s}$ from $S$: (i) for all $p$ in $P_A$, we have $z_p^s$ is in $A$, and $s_j=(z_p^s,i_p)$ whenever $e(j)=p$ (using twin-freeness here), and (ii) for all $p$ in $P_{\mathbb{C}\setminus A}$, we have $z_p^s$ in $\mathbb{C}\setminus A$, 
so $s_j=z_p^s$ whenever $e(j)=p$. 
And, there is a fixed $(\sigma_p)_{p \in P_{\mathbb{C}\setminus A}}$ so that,  for all $\vec{s}$ from $S$, and for all $p$ in $P_{\mathbb{C}\setminus A}$, we have $z_p^s \restriction k = \sigma_p$.

From the last condition, if $P_A=\emptyset$ then any distinct $\vec{s}$ and $\vec{t}$ from $S$ satisfy $\vec{s} \in U_t$ and $\vec{t} \in U_s$. 
Otherwise the family $\{ (z_p^s)_{p \in P_A} : \vec{s} \in S\}$ is an uncountable spaced subset of $A^{P_A}$, and so - since $A$ is super Luzin - is dense in some non-empty open set $V$ in $\mathbb{C}^{P_A}$. Fix some $\vec{s}$ from $S$ so that $(z_p^s)_{p \in P_A}$ is in $V$. 
The set of all $(w_p)_{p \in P_A}$ such that for all $p$ in $P_A$ we have $\Delta(z_p^s,w_p)\ge k$ and $f_{z_p^s}(w_p)=i_p$ is open, and has $(z_p^s)_{p \in P_A}$ in its closure. So it meets $V$ in an non-empty open set, and hence contains a $(z_p^t)_{p \in P_A}$ for some $\vec{t}$ from $S$, distinct from $\vec{s}$.

It remains to show $\vec{s} \in U_t$ and $\vec{t} \in U_s$. To do so we need to check all components of $
\vec{s}$ and $\vec{t}$. There are three cases. 
As $\Delta$ is symmetric, for $p$ in $P_A$, we have $(z_p^t,i_p) \in B((z_p^s,i_p),k)$, and conversely, $(z_p^s,i_p) \in B((z_p^t,i_p),k)$. 
For $p$ in $P_{\mathbb{C}\setminus A}$, we have $z_p^t \in B(z_p^s,k)$, and conversely. Finally, all $\vec{s}$ and $\vec{t}$ from $S$ agree on $R$.
\end{proof}

Under \textsc{CH} there are super Luzin subsets of the Cantor space, see \cite[Exercise V.6.4]{Kun11}. 
There are also super Luzin subsets of $\mathbb{C}$ after adding Cohen reals. (The proof of \cite[Lemma~2.14]{HK} gives a super Luzin subset of the irrationals, which is homeomorphic to a dense subset of the Cantor space.)
Applying the construction of $K_A$ to $A$ a super Luzin set gives, via Proposition~\ref{pr:K_A}, the following.

\begin{thm}\label{th:cpt_hg_not_c}
    It is consistent, in particular if there is a super Luzin subset of the Cantor set, that there is a compact hereditarily good space that is not cosmic.
\end{thm}

\section{The Pixley-Roy/O\v{c}an Hyperspace}\label{sec:hyper}

 Recall that for a $T_1$ space $X$ the Pixley-Roy/O\v{c}an space,  $\mathcal{F}[X]$, has underlying set all non-empty finite subsets of $X$, and basic open sets  $[F,U]=\{ G \in \mathcal{F}[X] : F \subseteq G \subseteq U\}$, where open $U$ contains finite $F$. 

\subsection{Twinning}

A Hausdorff space $X'$ is \emph{twinned} over a subset $A$ of a set $X$ if $X'$ has underlying set $(X \setminus A) \cup (A \times \{0,1\})$, and writing  $\pi : X' \to X$ for the natural projection:  for each $x$ and open neighborhood $U$, there is an open neighborhood $U'$ of $x$ contained in $U$ such that $U' \cap \pi^{-1} \{\pi(x)\} = \{x\}$ and for all $x'\ne x$ if $\pi^{-1}\{x'\}$ meets $U'$ then it is contained in $U'$. (Below we treat the $U'$ as being fixed for a given $x$ and $U$.) 
For each $(x,0)$ and $(x,1)$ in $X'$, fix disjoint open $U_{x,0}$ and $U_{x,1}$ so that $(x,i) \in U_{x,i}$.

\begin{prop}\label{pr:PR_twin} \ Let $X'$ be twinned over $A \subseteq X$, where $|A|=\kappa$, regular and uncountable. 

(i) The family $\{ [\{(x,0)\}, U_{x,0}'] \times [\{(x,1)\}, U_{x,1}'] : x \in A\}$ are pairwise disjoint non-empty open sets in $\mathcal{F}[X'] \times \mathcal{F}[X']$.

(ii) The family $\{ [\{(x,0),(x,1)\}, (U_{x,0}' \cap A\times\{0\}) \cup (U_{x,1}' \cap A\times\{1\})] : x \in A\}$ are pairwise disjoint non-empty sets in $\mathcal{F}[(A\times\{0\}) \oplus (A\times\{1\})]$.

(iii) If, for every $n \ge 1$, the twin-free tuples of $(X')^n$ contains no weakly separated subset of size $\kappa$, then $\mathcal{F}[X']$ is  $\kappa$-cc.
\end{prop}
\begin{proof} For (i), suppose $(F_0,F_1)$ is in both $[\{(x,0)\}, U_{x,0}'] \times [\{(x,1)\}, U_{x,1}']$ and $[\{(x',0)\}, U_{x',0}'] \times [\{(x',1)\}, U_{x',1}']$. Then $\{(x,i),(x',i)\} \subseteq F_i \subseteq U_{x,i}' \cap U_{x',i}'$, for $i=0,1$.  
Now if $x \ne x'$ then $(x',1) \in U_{x,0}' \cap U_{x,1}'$ -- contradicting these latter two open sets being disjoint.

The argument for (ii) is almost identical to that for (i).

Towards (iii), first note that every non-empty open set in $\mathcal{F}[X']$ contains a $[F,V]$ where $V=\bigcup_{x \in F} U_x'$. So suppose, for a contradiction, that $[F_\alpha,V_\alpha]$, of this form for $\alpha \in \kappa$, are pairwise disjoint.

By the pigeonhole principle and the $\Delta$-system lemma we may suppose the following hold. 
The finite sets $\pi[F_\alpha]$ for a $\Delta$-system with root $R$. There is a fixed $F^*$ so that $F^*=F_\alpha \cap \pi^{-1} R$ for all $\alpha$. Listing the set $G_\alpha=F_\alpha \setminus R = \{x_1^{\alpha},\ldots, x_m^{\alpha}\}$, it is independent of $\alpha$ whether $x_k^{\alpha}$ is in $A$, or which of the twins $(x_k^{\alpha},0), (x_k^{\alpha},1)$ is in $F_\alpha$.

For each $\alpha$ and $k$ fix $z_k^\alpha$ in $F_\alpha$ so that $\pi(z_k^\alpha)=x_k^{\alpha}$, taking the twin $(x_k^\alpha,0)$ if both twins are in $F_\alpha$. Then $\vec{z}_\alpha=(z_1^{\alpha},\ldots,z_m^{\alpha})$ is twin-free, and mutually distinct. By the hypothesis of (iii), the open sets, $\prod_k U_{z_k^\alpha}'$, do not weakly separate these tuples, so there are $\alpha \ne \beta$ such that, for all $k$ we have, $z_k^\alpha \in U_{z_k^\beta}'$ and $z_k^{\beta} \in U_{z_k^\alpha}'$. 

For each $k$, since $x_k^\alpha \ne x_k^\beta$, by the twinning property, every point of $F_\alpha$ projecting under $\pi$ to $x_k^\alpha$ is in $U_{z_k^\beta}'$. Combined with the fact that $F^* \subseteq F_\beta$ we see $F_\alpha \subseteq V_\beta$. Symmetrically, $F_\beta \subseteq V_\alpha$. Hence $[F_\alpha, V_\alpha]$ and $[F_\beta,V_\beta]$ meet -- contradiction.
\end{proof}

\subsection{The Hyperspace Examples}

For any subset $A$ of the Cantor space 
the space $K_A$ of the preceding section 
is evidently twinned over  $A \subseteq \mathbb{C}$. 

\begin{thm}\label{th:PR1}
    It is consistent, in particular if there is a super Luzin subset of the Cantor space, that:

 (i)  there is a space $X$ so that $X$ is hereditarily good but $\mathcal{F}[X]$ is not ccc; and   
    
 (ii) there is a space $Y$ such that $\mathcal{F}[Y]$ is ccc but $Y^2$ is not hereditarily good, further $Y$ can be chosen to be compact and first countable, so $\mathcal{F}[Y]$ is hereditarily metacompact and Moore but $\mathcal{F}[Y]^2$ is not ccc.
\end{thm}
\begin{proof}
    Fix $A$  a  super Luzin subset  of the Cantor space.

    Then Propositions~\ref{pr:K_A} and~\ref{pr:PR_twin} (parts (i) \& (iii)) tell us that $K_A$ is hereditarily good, and $\mathcal{F}[K_A]$ is ccc but $\mathcal{F}[K_A]^2$ is not. As $K_A$ is first countable we also know  (\cite{vD}) that $\mathcal{F}[K_A]$ is a hereditarily metacompact Moore space. Thus for part (ii) take $Y=K_A$. 

    As $K_A$ is hereditarily good its two subspaces, $X_0=A\times \{0\}$ and $X_1=A\times \{1\}$ are hereditarily good, and hence so is their disjoint union, $X=X_0 \oplus X_1$. Proposition~\ref{pr:PR_twin} (part (ii)) says that $\mathcal{F}[X]$ is not ccc. This gives part (i). 
\end{proof}

We remark that the first example follows easily from the existence of two spaces, $X_0$ and $X_1$ which are both hereditarily good, but whose product is not.  And Hart \& Kunen have constructed such a pair in \cite{HK3}. The second example is, to the author's knowledge, new, as is the first (and second) part of the next result.

Fix a tidy coloring $c$ satisfying $\Przero(\aleph_2,\aleph_2,2,\omega)$. Let $X_{0,1} = X_0 \cup X_1$ be the space associated with $c$ as in Section~\ref{sec:zfc_exs}. Identifying $X_i$ with $\kappa \times \{i\}$, and taking $A=\kappa=X$, we see that $X_{0,1}$ is twinned over $A \subseteq X$, and the reference to ``twins'' in that section corresponds to our use here.  
Taking $X=X_0 \oplus X_1$ and $Y=X_{0,1}$ and applying Propositions~\ref{pr:X01} and~\ref{pr:PR_twin} just as in the preceding argument, we get the following \textsc{ZFC} examples. 
\begin{thm}\label{th:PR2} \ In \textnormal{\textsc{ZFC}}:

(i)     there is a space $X$ such that $\hg{X} < c(\mathcal{F}[X])$; and 

(ii) there is a space $Y$ so that $c(\mathcal{F}[Y]) < \hg{Y^2}=\hg{Y^{\omega}}=c(\mathcal{F}[Y]^2)$. 
\end{thm}

\end{document}